\documentclass{amsart}

\usepackage[utf8]{inputenc}
\usepackage[T1]{fontenc}
\usepackage{mathrsfs} 
\usepackage{amsmath, amssymb, amsfonts}
\usepackage{graphicx}
\usepackage[english]{babel}
\usepackage{tikz-cd}
\usepackage{hyperref}
\hypersetup{colorlinks=true, linkcolor=blue, citecolor=blue}
\newtheorem{theorem}{Theorem}[section]

\newtheorem{proposition}[theorem]{Proposition}
\newtheorem{corollary}[theorem]{Corollary}
\newtheorem{definition}[theorem]{Definition}

\newtheorem{remark}[theorem]{Remark}
\newtheorem{example}[theorem]{Example}

\DeclareMathOperator{\Hom}{Hom}
\DeclareMathOperator{\Ext}{Ext}

\begin{document}

\title{Proper Classes Associated with Left Exact Preradicals}

\author{Fernando Cornejo-Montano}
\address{Facultad de Ciencias, UNAM, Mexico City}
\email{frhrc@ciencias.unam.mx}

\author{Frank Murphy-Hernandez}
\address{Facultad de Ciencias, UNAM, Mexico City}
\email{murphy@ciencias.unam.mx}

\date{\today}

\begin{abstract}
We compare Stenstr\"om's construction of proper classes via left exact preradicals with the construction of sub-bifunctors induced by preradicals on the extension bifunctor. For annihilator preradicals over commutative
hereditary rings, we relate these constructions through scalar multiplication of extensions. Over a principal ideal domain, we prove that the proper class projectively generated by $R/aR$, for a nonzero nonunit $a$, is induced by a preradical if and only if $a$ is square-free. This condition is equivalent to the coincidence of the two associated Stenstr\"om classes.
\end{abstract}

\maketitle
\section{Introduction}
\label{sec:introduction}

The theory of proper classes of short exact sequences provides a classical framework for relative homological algebra \cite{Buchsbaum1959,MacLane1963}. Two important aspects of this theory are the construction of proper classes by means of additive functors and their description through closed sub-bifunctors of the extension bifunctor. The former was developed by Stenstr\"om \cite{Stenstrom1967}, while the latter is rooted in the work of Butler and Horrocks \cite{ButlerHorrocks1961}; see also \cite{Buan2001,Cala2026}. The relationship between proper classes and torsion theories was investigated by Walker \cite{Walker1966} and by Raggi and R\'ios Montes \cite{RaggiRios1987Sublattices,RaggiRios1987ProperClasses}.

In \cite{PISEC}, we studied the realization of additive sub-bifunctors by preradicals, obtaining a criterion in terms of fully invariant submodules and a description of the realizing preradicals through simultaneous Raggi intervals. The purpose of the present paper is to compare this approach with Stenstr\"om's construction of proper classes by inverse images under left exact functors.

Let $R$ be a commutative ring with identity and let $\sigma$ be a left exact preradical on $R\text{-}\mathbf{Mod}$. Denote by $\mathcal E_0$ and $\mathcal E_1$ the proper classes of split short exact sequences and all short exact sequences, respectively. We consider the three classes
\[
\begin{aligned}
\mathcal A_\sigma&=\sigma^{-1}(\mathcal E_1),\\
\mathcal B_\sigma&=\sigma^{-1}(\mathcal E_0),\\
\mathcal C_\sigma&=\{\varepsilon\in\mathcal E_1:
[\varepsilon]\in\sigma(\Ext^1_R(C,A))\},
\end{aligned}
\]
where $A$ and $C$ are the end terms of $\varepsilon$. The first two are proper classes, whereas the third need not be. Our main question is whether $\mathcal A_\sigma$ or $\mathcal B_\sigma$ can be realized as $\mathcal C_\tau$ for some preradical $\tau$, not necessarily left exact.

After recalling the classical descriptions of the first two constructions in terms of relative projectivity and restriction of extensions, we study the annihilator preradical $\sigma_a(M)=M[a]$. Relating Stenstr\"om's construction to scalar multiplication of proper classes \cite{AlizadePancarSezen2004}, we show that $\mathcal B_{\sigma_a}=\mathcal C_{\tau_a}$ over commutative hereditary rings, where $\tau_a(M)=aM$. 

Our main result is that, over a principal ideal domain and for a nonzero nonunit $a$, the class $\mathcal A_{\sigma_a}$ is induced by a preradical if and only if $\mathcal A_{\sigma_a}=\mathcal B_{\sigma_a}$, or equivalently, if and only if $a$ is square-free. In contrast, $\mathcal C_{\sigma_a}$ is never a proper class under these hypotheses. Thus, the realization problem detects an arithmetic property of the element defining the annihilator preradical.

\section{Preliminaries}
\label{sec:common-language}

\subsection{Proper Classes of Short Exact Sequences}
\label{sec:proper-classes}

Throughout this work, $R$ denotes a commutative ring with identity, and all modules are unitary $R$-modules. We write 
\[
\mathbb E=\Ext^1_R(-,-),
\]
whose values are regarded as $R$-modules with their natural structure.

For a short exact sequence
\[
\varepsilon:0\longrightarrow A\longrightarrow B \longrightarrow C\longrightarrow 0,
\]
we denote its extension class by $[\varepsilon]\in\mathbb E(C,A)$.

We denote by $\mathcal E_0$ and $\mathcal E_1$ the classes of all split short exact sequences and all short exact sequences, respectively.

\begin{definition}[Proper monomorphisms and epimorphisms]
\label{def:proper-mono-epi}
Let $\mathcal E\subseteq\mathcal E_1$ be a class of short exact sequences. A monomorphism $x\colon A\to B$ is an \emph{$\mathcal E$-monomorphism}, or a \emph{proper monomorphism}, if there exists an epimorphism $y\colon B\to C$ such that
\[
0\longrightarrow A\xrightarrow{\;x\;}B\xrightarrow{\;y\;}C\longrightarrow 0
\]
belongs to $\mathcal E$. Dually, an epimorphism $y\colon B\to C$ is an \emph{$\mathcal E$-epimorphism}, or a \emph{proper epimorphism}, if there exists a monomorphism $x\colon A\to B$ such that the displayed sequence belongs to $\mathcal E$.
\end{definition}

\begin{definition}[Buchsbaum proper class]
\label{def:buchsbaum-proper-class}
A class $\mathcal E\subseteq\mathcal E_1$ of short exact sequences is called a \emph{proper class} if it satisfies the following conditions:

\begin{enumerate}
    \item[(P1)] $\mathcal E$ is closed under     isomorphisms of short exact sequences.

    \item[(P2)] $\mathcal E_0\subseteq\mathcal E$.

    \item[(P3)] The composite of two     $\mathcal E$-monomorphisms is an     $\mathcal E$-monomorphism.

    \item[(P3$'$)] The composite of two     $\mathcal E$-epimorphisms is an     $\mathcal E$-epimorphism.

    \item[(P4)] If $f$ and $g$ are monomorphisms     and $gf$ is an $\mathcal E$-monomorphism,     then $f$ is an $\mathcal E$-monomorphism. 

    \item[(P4$'$)] If $f$ and $g$ are epimorphisms     and $gf$ is an $\mathcal E$-epimorphism,     then $g$ is an $\mathcal E$-epimorphism.
\end{enumerate}
\end{definition}

We denote by $\mathbf{PC}(R)$ the collection of proper classes in $R\text{-}\mathbf{Mod}$, ordered by inclusion. Its least and greatest elements are $\mathcal E_0$ and $\mathcal E_1$, respectively.

Every proper class is closed under finite direct sums and direct summands, as well as under pullbacks and pushouts (see \cite[Chapter XII, Section 4]{MacLane1963} and \cite[Section 2]{Stenstrom1967}).

If $\mathcal E$ is a proper class, we denote by
\[
\Ext^1_{\mathcal E}(C,A)\subseteq\Ext^1_R(C,A)
\]
the subgroup of extension classes represented by short exact sequences belonging to $\mathcal E$ with ends $C$ and $A$. Thus $\xi\in\Ext^1_{\mathcal E}(C,A)$ if and only if the sequence
\[
0\longrightarrow A\longrightarrow B\longrightarrow C\longrightarrow 0
\]
representing $\xi$ lies in $\mathcal E$. Since every proper class is closed under finite direct sums, pullbacks, and pushouts, it is also closed under Baer sums. Consequently, $\Ext^1_{\mathcal E}(C,A)$ is a subgroup of $\Ext^1_R(C,A)$.

Moreover, $\Ext^1_{\mathcal E}(-,-)$ is an additive sub-bifunctor of $\Ext^1_R(-,-)$. Indeed, if $\xi\in\Ext^1_{\mathcal E}(C,A)$ and $f\colon A\to A'$ is an $R$-linear map, then the pushout $f_*\xi\in\Ext^1_R(C,A')$ is represented by a sequence in $\mathcal E$ by stability under pushouts. Similarly, if $g\colon C'\to C$ is $R$-linear, then the pullback $g^*\xi\in\Ext^1_R(C',A)$ is represented by a sequence in $\mathcal E$ by stability under pullbacks. Since $R$ is commutative, the natural scalar action of $R$ on $\Ext^1_R(C,A)$ is compatible with these pushouts and pullbacks, so $\Ext^1_{\mathcal E}(C,A)$ is an $R$-submodule of $\Ext^1_R(C,A)$ for every pair of objects $C,A$.

Conversely, let $\mathbb F\subseteq\Ext^1_R(-,-)$ be an additive sub-bifunctor. Define $\mathcal E_{\mathbb F}\subseteq\mathcal E_1$ to be the class of all short exact sequences whose extension class lies in $\mathbb F$. Thus a sequence
\[
0\longrightarrow A\longrightarrow B\longrightarrow C\longrightarrow 0
\]
belongs to $\mathcal E_{\mathbb F}$ if and only if its class $\xi$ belongs to $\mathbb F(C,A)$. We say that $\mathbb F$ is \emph{closed} if the class of $\mathbb F$-proper epimorphisms is closed under composition, equivalently if the class of $\mathbb F$-proper monomorphisms is closed under composition. Here a $\mathbb F$-proper epimorphism is an epimorphism whose kernel sequence has extension class in $\mathbb F$, and a $\mathbb F$-proper monomorphism is defined dually.

\begin{theorem}[{\cite{ButlerHorrocks1961,Buan2001,Cala2026}}]
\label{thm:proper-classes-sub-bifunctors}
The assignments
\[
\mathcal E\longmapsto\Ext^1_{\mathcal E}(-,-),
\qquad
\mathbb F\longmapsto\mathcal E_{\mathbb F}
\]
define mutually inverse order-preserving correspondences between proper classes of short exact sequences and closed additive sub-bifunctors of $\mathbb E$.
\end{theorem}

\subsection{Left Exact Preradicals}
\label{sec:left-exact-preradicals}

We denote by $R\text{-}\mathrm{pr}$ the ordered collection of preradicals on $R\text{-}\mathbf{Mod}$. Recall from \cite{PISEC} that a preradical $\sigma$ is a subfunctor of the identity functor, so that $\sigma(M)\leq M$ for every $R$-module $M$ and $f(\sigma(M))\subseteq\sigma(N)$ for every $R$-linear map $f\colon M\to N$. The collection $R\text{-}\mathrm{pr}$ is ordered pointwise by $\sigma\leq\tau$ if and only if $\sigma(M)\leq\tau(M)$ for every $M$, and meets and joins of admissible families are computed pointwise inside the submodule lattices $\operatorname{Sub}_R(M)$, under the set-theoretic conventions of \cite[Remark~2.5]{PISEC}; we do not assume that $R\text{-}\mathrm{pr}$ itself is a set. We shall use throughout that every preradical is additive, so that $\sigma(M\oplus N)=\sigma(M)\oplus\sigma(N)$ under the canonical identification. Among the many properties a preradical may enjoy, four play a distinguished role in the present work and must be kept strictly separate: left exactness, idempotence, radicality, and closure with respect to the extension bifunctor. The purpose of this subsection is to recall the first three and to record their logical relations, leaving the fourth for the sections that follow.

A preradical $\sigma$ is \emph{left exact} if, for every submodule $N\leq M$, one has
\[
\sigma(N)=N\cap\sigma(M).
\]
Equivalently, $\sigma$ is left exact if and only if it preserves kernels, that is, if for every exact sequence $0\to N\to M\to M/N\to 0$ the induced sequence $0\to\sigma(N)\to\sigma(M)\to\sigma(M/N)$ is exact. The equivalence is standard; we shall use the submodule formulation, which is the one adapted to the computations below. A left exact preradical is necessarily idempotent, as follows by taking $N=\sigma(M)$ in the defining identity. A preradical $\sigma$ is called a radical if
\[
\sigma(M/\sigma(M))=0
\]
for every $R$-module $M$.

A left exact radical is called a hereditary radical. Left exactness does not imply radicality.

\begin{example}
Let $p$ be a prime. The preradical 
\[
\sigma_p(G)=G[p]
\]
on $\mathbf{Ab}$ is left exact and hence idempotent. However, it is not a radical, since for $G=\mathbb Z/p^2\mathbb Z$ we have
\[
\sigma_p(G/\sigma_p(G))\neq 0.
\]
Its radical hull is the $p$-primary torsion radical $t_p$.
\end{example}

\subsection{Stenström's Inverse Image Construction}
\label{sec:stenstrom-construction}

We recall the following classical result of Stenstr\"om \cite[Proposition~2.1]{Stenstrom1967}, which we do not claim to be new and which we state only to fix notation and terminology.

\begin{theorem}[Stenstr\"om]
\label{thm:stenstrom-inverse-image}
Let $T\colon R\text{-}\mathbf{Mod}\to S\text{-}\mathbf{Mod}$ be an additive left exact functor, and let $\mathcal F$ be a proper class in $S\text{-}\mathbf{Mod}$. Then
\[
T^{-1}(\mathcal F)
:=
\bigl\{\varepsilon\in\mathcal E_1 : T(\varepsilon)\in\mathcal F\bigr\}
\]
is a proper class in $R\text{-}\mathbf{Mod}$. Here $\varepsilon$ runs over the short exact sequences of $R$-modules and $T(\varepsilon)$ denotes the sequence obtained by applying $T$ termwise.
\end{theorem}

In particular, every left exact preradical $\sigma\in R\text{-}\mathrm{pr}$ determines two proper classes
\[
\mathcal A_\sigma=\sigma^{-1}(\mathcal E_1),
\qquad
\mathcal B_\sigma=\sigma^{-1}(\mathcal E_0),
\]
satisfying
\[
\mathcal E_0\subseteq\mathcal B_\sigma
\subseteq\mathcal A_\sigma\subseteq\mathcal E_1.
\]

\subsection{Sub-Bifunctors Induced by Preradicals}
\label{sec:induced-sub-bifunctors-R}

For every preradical $\tau\in R\text{-}\mathrm{pr}$, the composition
\[
\mathbb E_\tau=\tau\circ\mathbb E
\]
defines an additive sub-bifunctor of $\mathbb E$.

We denote by $\mathcal C_\tau$ the class of short exact sequences whose extension classes belong to $\mathbb E_\tau$, and write
\[
\Phi_{\mathbb E}(\tau)=\mathbb E_\tau.
\]

We now recall, in the form of short statements with references, the results of \cite{PISEC} which will be used in the sequel. No proof is reproduced here, and the reader is referred to the corresponding statements of that article.

\begin{theorem}[Realization criterion; {\cite[Theorem~3.5]{PISEC}}]
\label{thm:realization-R}
Let $\mathbb F\subseteq\mathbb E$ be an additive sub-bifunctor. Then $\mathbb F$ is induced by a preradical, that is, $\mathbb F=\mathbb E_\tau$ for some $\tau\in R\text{-}\mathrm{pr}$, if and only if $\mathbb F(C,A)$ is a fully invariant $R$-submodule of $\mathbb E(C,A)$ for every pair of $R$-modules $C,A$. Here full invariance is taken with respect to all $R$-linear endomorphisms of $\Ext^1_R(C,A)$.
\end{theorem}

Theorem~\ref{thm:realization-R} is the specialization to $R\text{-}\mathbf{Mod}$ of \cite[Theorem~3.5]{PISEC}, where the statement is formulated for biadditive bifunctors with values in a module category; the proof uses only biadditivity and naturality, both of which hold in the present setting. We emphasize that full invariance is required pointwise for every pair $(C,A)$, and that this pointwise condition is equivalent, by biadditivity, to the compatibility of the prescribed values $\mathbb F(C,A)\subseteq\mathbb E(C,A)$ across all pairs of objects.

\begin{theorem}[Adjoint triple;{\cite[Theorem~3.7 and Corollary~3.8]{PISEC}}]
\label{thm:adjoint-triple-R}
There are order-preserving maps
\[
\alpha_{\mathbb E}\colon \operatorname{Sub}(\mathbb E)\longrightarrow R\text{-}\mathrm{pr},
\qquad
\Phi_{\mathbb E}\colon R\text{-}\mathrm{pr}\longrightarrow \operatorname{Sub}(\mathbb E),
\qquad
\omega_{\mathbb E}\colon \operatorname{Sub}(\mathbb E)\longrightarrow R\text{-}\mathrm{pr},
\]
with $\Phi_{\mathbb E}(\tau)=\mathbb E_\tau$, satisfying the adjunctions
\[
\alpha_{\mathbb E}\dashv\Phi_{\mathbb E}\dashv\omega_{\mathbb E}.
\]
If $\mathbb F\subseteq\mathbb E$ is realizable, that is, $\mathbb F=\mathbb E_\tau$ for some $\tau$, then the set of preradicals $\sigma$ with $\Phi_{\mathbb E}(\sigma)=\mathbb F$ is the interval
\[
[\alpha_{\mathbb E}(\mathbb F),\omega_{\mathbb E}(\mathbb F)]
\]
in $R\text{-}\mathrm{pr}$, and both endpoints belong to this interval. If $\mathbb F$ is not realizable, this interval is empty.
\end{theorem}

The extremal preradicals $\alpha_{\mathbb E}(\mathbb F)$ and $\omega_{\mathbb E}(\mathbb F)$ are defined as the pointwise join and meet of the Raggi preradicals $\alpha_{\mathbb F(C,A)}^{\mathbb E(C,A)}$ and $\omega_{\mathbb F(C,A)}^{\mathbb E(C,A)}$ over all pairs $(C,A)$, exactly as in \cite[Definition~3.3]{PISEC}.  

\begin{theorem}[Closedness criterion; {\cite[Theorem~2.3]{PISEC}}]
\label{thm:closedness-R}
Let $\tau\in R\text{-}\mathrm{pr}$. The class $\mathcal C_\tau$ is a proper class in $R\text{-}\mathbf{Mod}$ if and only if the sub-bifunctor $\mathbb E_\tau$ is closed, that is, if and only if the class of $\mathbb E_\tau$-proper epimorphisms is closed under composition, equivalently the class of $\mathbb E_\tau$-proper monomorphisms is closed under composition. In that case $(\mathcal C_\tau,\mathbb E_\tau)$ corresponds to a proper class in the sense of Theorem~\ref{thm:proper-classes-sub-bifunctors}.
\end{theorem}

\section{The Three Constructions and Their Immediate Relations}
\label{sec:three-constructions-ch2}
 
Throughout this section, $\sigma\in R\text{-}\mathrm{pr}$ is a left exact preradical. We study the proper classes
\[
\mathcal A_\sigma=\sigma^{-1}(\mathcal E_1),
\qquad
\mathcal B_\sigma=\sigma^{-1}(\mathcal E_0),
\]
and compare them with the class $\mathcal C_\sigma$ associated with the induced sub-bifunctor $\mathbb E_\sigma=\sigma\circ\mathbb E$.

Our main purpose is to determine when $\mathcal A_\sigma$ and $\mathcal B_\sigma$ can be realized by a preradical.

\subsection{Description of $\mathcal A_\sigma$ via Liftings}
\label{sec:description-A-sigma}

Let $\sigma\in R\text{-}\mathrm{pr}$ be left exact and let $\mathbb E=\Ext^1_R(-,-)$. We begin with the characterization of the $\mathcal A_\sigma$-proper epimorphisms announced in Section~\ref{sec:three-constructions-ch2}.

\begin{proposition}[$\mathcal A_\sigma$-proper epimorphisms]
\label{prop:A-sigma-proper-epi}
An epimorphism $g\colon B\to C$ is an $\mathcal A_\sigma$-proper epimorphism if and only if
\[
\sigma(g)\colon\sigma(B)\longrightarrow\sigma(C)
\]
is surjective.
\end{proposition}

\begin{proof}
Since $\sigma$ is left exact, the sequence
\[
0\longrightarrow\sigma(\ker g) \longrightarrow\sigma(B) \xrightarrow{\sigma(g)}\sigma(C) \longrightarrow 0
\]
is exact if and only if $\sigma(g)$ is surjective. The assertion follows from the definition of $\mathcal A_\sigma$.
\end{proof}

For a collection $\mathcal T$ of $R$-modules, we denote by $\pi^{-1}(\mathcal T)$ the proper class projectively generated by $\mathcal T$; that is, the class of short exact sequences whose epimorphisms $g$ satisfy that
$\Hom_R(T,g)$ is surjective for every $T\in\mathcal T$ (see \cite[Proposition~2.2]{Stenstrom1967}).

Consider the classes
\[
\mathcal T_\sigma = \{M\in R\text{-}\mathbf{Mod}:\sigma(M)=M\}
\]
and
\[
\mathcal K_\sigma =\{R/I\mid I\text{ is an ideal of }R,\ \sigma(R/I)=R/I\}.
\]

\begin{proposition}
\label{prop:comparison-K-sigma}
The following inclusions hold:
\[
\mathcal B_\sigma \subseteq\pi^{-1}(\mathcal K_\sigma) \subseteq\mathcal A_\sigma.
\]
\end{proposition}

\begin{proof}
Let $g\colon B\to C$ be a $\mathcal B_\sigma$-proper epimorphism. Since $\sigma(g)$ admits a section and every morphism $K\to C$, with $K\in\mathcal K_\sigma$, factors through $\sigma(C)$, the first inclusion follows.

For the second inclusion, suppose that $g$ is a $\pi^{-1}(\mathcal K_\sigma)$-proper epimorphism. Given $x\in\sigma(C)$, left exactness yields
\[
\sigma(Rx)=Rx\cap\sigma(C)=Rx.
\]
Since $Rx$ is isomorphic to a module in $\mathcal K_\sigma$, the inclusion $Rx\hookrightarrow C$ lifts to a morphism $h\colon Rx\to B$.

By naturality,
\[
h(x)\in h(\sigma(Rx))\subseteq\sigma(B).
\]
Consequently, $\sigma(g)(h(x))=x$, and hence $\sigma(g)$ is surjective.
\end{proof}

\subsection{Description of $\mathcal B_\sigma$ via Restriction of Extensions}
\label{sec:description-B-sigma}

Let $\mathbb F_{\mathcal B}$ denote the closed additive sub-bifunctor associated with $\mathcal B_\sigma$. For every $R$-module $C$, consider the canonical short exact sequence
\[
0\longrightarrow\sigma(C) \xrightarrow{j_C} C \xrightarrow{q_C} C/\sigma(C) \longrightarrow 0.
\]

\begin{proposition}
\label{prop:B-sigma-formula}
For every pair of $R$-modules $C,A$, one has
\[
\mathbb F_{\mathcal B}(C,A) = \ker(j_C^*) = \operatorname{im}(q_C^*),
\]
where
\[
j_C^*\colon\Ext^1_R(C,A) \longrightarrow\Ext^1_R(\sigma(C),A)
\]
and
\[
q_C^*\colon\Ext^1_R(C/\sigma(C),A) \longrightarrow\Ext^1_R(C,A)
\]
are the induced homomorphisms.
\end{proposition}

\begin{proof}
Let $\delta=[\varepsilon]$, where
\[
\varepsilon: 0\longrightarrow A\longrightarrow B \xrightarrow{g}C\longrightarrow 0.
\]

The equality $j_C^*(\delta)=0$ holds if and only if there exists a morphism $s\colon\sigma(C)\to B$ such that $gs=j_C$.

Since $\sigma$ is idempotent, naturality gives
\[
s(\sigma(C)) = s(\sigma^2(C)) \subseteq\sigma(B).
\]
Thus $s$ corestricts to a section of $\sigma(g)$. Conversely, every section of $\sigma(g)$ induces a lifting of $j_C$ along $g$.

By left exactness, $\sigma(\varepsilon)$ is split exact if and only if $\sigma(g)$ admits a section. Consequently,
\[
\mathbb F_{\mathcal B}(C,A)=\ker(j_C^*).
\]

The second equality follows from the exact sequence
\[
\Ext^1_R(C/\sigma(C),A) \xrightarrow{q_C^*} \Ext^1_R(C,A) \xrightarrow{j_C^*} \Ext^1_R(\sigma(C),A).
\]
\end{proof}

The preceding formula is closely related to the classical computation of relative extensions by Walker \cite[Corollary~2.9]{Walker1966}, subsequently recalled by Stenstr\"om \cite[Proposition~5.2]{Stenstrom1967} in the setting of torsion theories. We have included a direct proof in the language of left exact preradicals for completeness.

\subsection{Interpretation of $\mathcal B_\sigma$ as a Projectively Generated Class}
\label{sec:B-sigma-projective}

\begin{corollary}[{\cite[Section~5]{Stenstrom1967},cf.~\cite[Section~2]{Walker1966}}]
\label{cor:B-sigma-projective}
The proper class $\mathcal B_\sigma$ is projectively generated by $\mathcal T_\sigma$. More precisely,
\[
\mathcal B_\sigma=\pi^{-1}(\mathcal T_\sigma).
\]
\end{corollary}

\begin{proof}
Every morphism $f\colon T\to C$, with $T\in\mathcal T_\sigma$, factors through $j_C\colon\sigma(C)\hookrightarrow C$. Consequently, if $\sigma(g)$ admits a section, then every such morphism lifts along $g$.

Conversely, since $\sigma(C)\in\mathcal T_\sigma$, the lifting property applied to $j_C$ yields a morphism $s\colon\sigma(C)\to B$ satisfying $gs=j_C$. By the proof of Proposition~\ref{prop:B-sigma-formula}, this is equivalent to the existence of a section of $\sigma(g)$.
\end{proof}

Combining this result with Proposition~\ref{prop:comparison-K-sigma}, we obtain
\[
\mathcal B_\sigma = \pi^{-1}(\mathcal T_\sigma) \subseteq \pi^{-1}(\mathcal K_\sigma) \subseteq \mathcal A_\sigma.
\]

\subsection{Realization Criteria by Preradicals}
\label{sec:realization-criteria-ch2}

For a proper class $\mathcal X$, let 
\[
\mathbb F_{\mathcal X} = \Ext^1_{\mathcal X}(-,-)
\]
denote its associated closed additive sub-bifunctor.

By Theorem~\ref{thm:realization-R}, the class $\mathcal X$ is realized by a preradical if and only if $\mathbb F_{\mathcal X}(C,A)$ is fully invariant in $\mathbb E(C,A)$ for every pair of $R$-modules $C,A$.  Whenever $\mathcal X$ is realizable, the collection of its realizing preradicals is the interval
\[
\bigl[ \alpha_{\mathbb E}(\mathbb F_{\mathcal X}), \omega_{\mathbb E}(\mathbb F_{\mathcal X}) \bigr]
\]
by Theorem~\ref{thm:adjoint-triple-R}.

We record the following consequence, which will be used in the next section.

\begin{corollary}[Non-realization criterion]
\label{cor:non-realization}
Let $\mathcal X$ be a proper class. Suppose there exist pairs of $R$-modules $(C,A)$ and $(D,B)$ and an $R$-linear isomorphism
\[
u\colon\mathbb E(C,A)\longrightarrow\mathbb E(D,B)
\]
such that
\[
u(\mathbb F_{\mathcal X}(C,A)) \neq\mathbb F_{\mathcal X}(D,B).
\]
Then $\mathcal X$ is not realized by any preradical.
\end{corollary}

\begin{proof}
If $\mathbb F_{\mathcal X}=\tau\circ\mathbb E$ for some preradical $\tau$, naturality applied to $u$ and $u^{-1}$ yields
\[
u(\tau(\mathbb E(C,A))) = \tau(\mathbb E(D,B)),
\]
contrary to the hypothesis.
\end{proof}

\section{Annihilator Preradicals over Principal Ideal Domains}
\label{sec:annihilator-preradicals}

For a commutative ring $R$ and an element $a\in R$, we consider the annihilator preradical 
\[
\sigma_a(M)=M[a]=\{x\in M\mid ax=0\}.
\]

Since
\[
\sigma_a(N)=N\cap\sigma_a(M)
\]
for every submodule $N\leq M$, the preradical $\sigma_a$ is left exact and hence idempotent.

Moreover, there is a natural isomorphism
\[
\Hom_R(R/aR,M)\cong M[a], \qquad \varphi\longmapsto\varphi(1+aR).
\]

We study the three constructions associated with $\sigma_a$, with particular emphasis on the case where $R$ is a principal ideal domain.

\subsection{First Construction: The Class $\mathcal A_{\sigma_a}$}
\label{sec:A-sigma-a}

\begin{proposition}
\label{prop:A-sigma-a-projective}
Let $R$ be a commutative ring and let $a\in R$. Then
\[
\mathcal A_{\sigma_a} = \pi^{-1}(\{R/aR\}).
\]
\end{proposition}

\begin{proof}
By Proposition~\ref{prop:A-sigma-proper-epi}, an epimorphism $g\colon B\to C$ is $\mathcal A_{\sigma_a}$-proper if and only if
\[
\sigma_a(g)\colon B[a]\longrightarrow C[a]
\]
is surjective. Under the natural isomorphism $\sigma_a(-)\cong\Hom_R(R/aR,-)$, this is equivalent to the surjectivity of $\Hom_R(R/aR,g)$. The assertion follows from the definition of $\pi^{-1}(\{R/aR\})$.
\end{proof}

This identifies $\mathcal A_{\sigma_a}$ with a classical relative purity determined by the finitely presented module $R/aR$. When $a$ is a prime element of a principal ideal domain, this construction is related to neatness. For the study of neatness and related notions of purity over commutative rings, see \cite{Fuchs2012Neat,MermutTurkoglu2020}.

\subsection{Second Construction: Computation of the Sub-Bifunctor of $\mathcal B_{\sigma_a}$}
\label{sec:B-sigma-a-computation}

Scalar multiplication of proper classes was studied in \cite{AlizadePancarSezen2004}. The following proposition relates this construction to Stenstr\"om's inverse image construction over commutative hereditary rings.

\begin{proposition}
\label{prop:B-sigma-a-computation}
Let $R$ be a commutative hereditary ring and let $a\in R$. Then
\[
\mathbb F_{\mathcal B_{\sigma_a}}(C,A) = a\Ext^1_R(C,A)
\]
for every pair of $R$-modules $C,A$.
\end{proposition}

\begin{proof}
Consider the short exact sequences
\[
0\longrightarrow C[a]\xrightarrow{j}C \xrightarrow{q}aC\longrightarrow 0
\]
and
\[
0\longrightarrow aC\xrightarrow{i}C \longrightarrow C/aC\longrightarrow 0.
\]
By Proposition~\ref{prop:B-sigma-formula},
\[
\mathbb F_{\mathcal B_{\sigma_a}}(C,A) = \ker(j^*)=\operatorname{im}(q^*).
\]

Since $R$ is hereditary, $\Ext^2_R(C/aC,A)=0$, and hence the induced map
\[
i^*\colon\Ext^1_R(C,A)\longrightarrow \Ext^1_R(aC,A)
\]
is surjective.

Moreover, $iq=a\cdot 1_C$, so
\[
q^*i^*=(iq)^* =a\cdot 1_{\Ext^1_R(C,A)}.
\]
Consequently,
\[
\operatorname{im}(q^*) =\operatorname{im}(q^*i^*) =a\Ext^1_R(C,A),
\]
as desired.
\end{proof}

\begin{corollary}
\label{cor:B-sigma-a-multiplication}
Let $R$ be a commutative hereditary ring. The multiplication preradical
\[
\tau_a(M)=aM
\]
is an $\mathbb E$-closed radical satisfying
\[
\mathcal B_{\sigma_a}=\mathcal C_{\tau_a}.
\]
\end{corollary}

\begin{proof}
The equality follows immediately from Proposition~\ref{prop:B-sigma-a-computation}. Since $\mathcal B_{\sigma_a}$ is a proper class, $\tau_a$ is $\mathbb E$-closed. Finally,
\[
\tau_a(M/\tau_a(M))=a(M/aM)=0,
\]
so $\tau_a$ is a radical.
\end{proof}

\begin{remark}
\label{rem:B-sigma-a-arbitrary-ring}
For an arbitrary commutative ring, the preceding argument yields the inclusion
\[
a\Ext^1_R(C,A) \subseteq \mathbb F_{\mathcal B_{\sigma_a}}(C,A).
\]
Equality follows whenever $\Ext^2_R(C/aC,A)=0$.
\end{remark}

\subsection{Third Construction: Annihilation of Extensions}
\label{sec:C-sigma-a}

By definition,
\[
\mathbb E_{\sigma_a}(C,A) = \Ext^1_R(C,A)[a].
\]
Notice that the submodules $a\Ext^1_R(C,A)$ and $\Ext^1_R(C,A)[a]$ are, respectively, the image and the kernel of multiplication by $a$, and need not coincide.

The following argument is an adaptation of the construction used in \cite[Theorem~4.20]{PISEC}.

\begin{proposition}
\label{prop:C-sigma-a-not-proper}
Let $R$ be a principal ideal domain. If $a\in R$ is neither zero nor a unit, then $\mathcal C_{\sigma_a}$ is not a proper class.
\end{proposition}

\begin{proof}
Choose a prime element $p\in R$ dividing $a$ and write
\[
a=p^m b, \qquad m\geq1,\quad p\nmid b.
\]
Set $P_j=R/p^jR$ and consider the canonical epimorphisms
\[
P_{4m}\xrightarrow{g}P_{3m} \xrightarrow{f}P_{2m}.
\]

Since both kernels are isomorphic to $P_m$, their associated extension classes are annihilated by $p^m$, and hence by $a$. Thus $f$ and $g$ are $\mathcal C_{\sigma_a}$-epimorphisms.

However, their composite determines the short exact sequence
\[
0\longrightarrow P_{2m}\longrightarrow P_{4m}\xrightarrow{fg}P_{2m} \longrightarrow 0,
\]
whose extension class is a generator of
\[
\Ext^1_R(P_{2m},P_{2m})\cong P_{2m}.
\]

Since $p^{2m}\nmid a$, this class is not annihilated by $a$. Consequently, $fg$ is not a $\mathcal C_{\sigma_a}$-epimorphism.

Therefore the class of $\mathcal C_{\sigma_a}$-epimorphisms is not closed under composition, and $\mathcal C_{\sigma_a}$ is not a proper class.
\end{proof}

The extremal cases are immediate: $\mathcal C_{\sigma_0}=\mathcal E_1$, whereas $\mathcal C_{\sigma_a}=\mathcal E_0$ whenever $a$ is a unit.

\subsection{When the Two Stenström Classes Coincide}
\label{sec:coincidence-stenstrom-classes}

\begin{theorem}
\label{prop:coincidence-criterion}
Let $R$ be a principal ideal domain and let $a\in R$ be neither zero nor a unit. The following conditions are equivalent:
\begin{enumerate}
    \item[(i)] $a$ is square-free.
    \item[(ii)]     $\mathcal A_{\sigma_a}=\mathcal B_{\sigma_a}$.
    \item[(iii)] $\mathcal A_{\sigma_a}$ is induced     by a preradical on $R\text{-}\mathbf{Mod}$.
\end{enumerate}
\end{theorem}

\begin{proof}
\emph{(i)$\Rightarrow$(ii).}
If $a$ is square-free, then the Chinese remainder theorem implies that $R/aR$ is a finite product of fields, and hence a semisimple ring.

For every $\varepsilon\in\mathcal A_{\sigma_a}$, the sequence $\sigma_a(\varepsilon)$ is a short exact sequence of $R/aR$-modules. By semisimplicity, it splits. Consequently,
\[
\mathcal A_{\sigma_a}\subseteq\mathcal B_{\sigma_a}.
\]
The reverse inclusion always holds.

\emph{(ii)$\Rightarrow$(iii).} This follows from Corollary~\ref{cor:B-sigma-a-multiplication}, since
\[
\mathcal B_{\sigma_a}=\mathcal C_{\tau_a}, \qquad \tau_a(M)=aM.
\]

\emph{(iii)$\Rightarrow$(i).} Suppose that $p^2\mid a$ for some prime element $p\in R$. Consider the short exact sequences
\[
\varepsilon_1: 0\longrightarrow R/pR\xrightarrow{\iota} R/p^2R\xrightarrow{\pi}R/pR \longrightarrow 0,
\]
where $\iota(\overline{r})=\overline{pr}$ and $\pi$ is the canonical projection, and
\[
\varepsilon_2: 0\longrightarrow R\xrightarrow{p\cdot 1_R} R\longrightarrow R/pR\longrightarrow 0.
\]

Since $p^2\mid a$, the preradical $\sigma_a$ acts as the identity on every term of $\varepsilon_1$. Hence $\varepsilon_1\in\mathcal A_{\sigma_a}$.

On the other hand, $\sigma_a(R)=0$ and $\sigma_a(R/pR)=R/pR$. Therefore $\sigma_a(\varepsilon_2)$ is the sequence 
\[
0\longrightarrow 0\longrightarrow 0 \longrightarrow R/pR\longrightarrow 0,
\]
which is not exact. Thus $\varepsilon_2\notin\mathcal A_{\sigma_a}$.

Using the standard projective resolution of $R/pR$, we obtain the isomorphisms
\[
\Ext^1_R(R/pR,R/pR)\cong R/pR \cong\Ext^1_R(R/pR,R),
\]
under which $[\varepsilon_1]$ and $[\varepsilon_2]$ correspond to generators.

Consequently, there exists an $R$-linear isomorphism
\[
u\colon\Ext^1_R(R/pR,R/pR) \longrightarrow\Ext^1_R(R/pR,R)
\]
such that
\[
u([\varepsilon_1])=[\varepsilon_2].
\]

By Corollary~\ref{cor:non-realization}, $\mathcal A_{\sigma_a}$ cannot be induced by any preradical.
\end{proof}

Thus, over a principal ideal domain, the square-freeness of $a$ determines both the coincidence of the two Stenstr\"om classes associated with $\sigma_a$ and the realizability of $\mathcal A_{\sigma_a}$ by a preradical.

\bibliography{biblio}
\bibliographystyle{amsplain}

\end{document}